%% file: main-ieee.tex
\documentclass[letterpaper, 10 pt, conference]{ieeeconf}  

\IEEEoverridecommandlockouts                              

\usepackage{amsmath,amssymb,amsfonts}
\allowdisplaybreaks 
\usepackage{graphicx}
\usepackage{textcomp}
\usepackage{amsfonts}
\usepackage{mathrsfs}
\usepackage{mathtools}
\usepackage{bm}
\usepackage{algorithm}
\usepackage{algpseudocodex}
\usepackage{xcolor}
\usepackage{cite}
\usepackage{tikz}
\usetikzlibrary{shapes.symbols,arrows.meta}
\usepackage{xparse}
\usepackage{hyperref}

\newtheorem{theorem}{Theorem}
\newtheorem{proposition}{Proposition}
\newtheorem{lemma}{Lemma}
\newtheorem{remark}{Remark}%
\newtheorem{definition}{Definition}%
\newtheorem{assumption}{Assumption}

\title{\LARGE \bf
Learning to Inject Liquidity: Online Control of Financial Networks under Unpredictable Shocks*
}

\author{Vincent~Leon$^{1}$~and~S.~Rasoul~Etesami$^{2}$
\thanks{*This work was supported by the Air Force Office of Scientific Research
under award number FA9550-23-1-0107.}
\thanks{$^{1}$Vincent Leon is with the Department of Decision and Control Systems, KTH
        Royal Institute of Technology, SE-100 44 Stockholm, Sweden
        (e-mail: {\tt\small vleon@kth.se}).
        This work was done when he was with the University of Illinois
        Urbana-Champaign. Corresponding author.}%
\thanks{$^{2}$S.~Rasoul Etesami is with the Department of Industrial \& Enterprise
        Systems Engineering, Department of Electrical \& Computer Engineering, and
        Coordinated Science Laboratory, University of Illinois Urbana-Champaign, 
        Urbana, IL 61801, USA
        (e-mail: {\tt\small etesami1@illinois.edu}).}%
}

\input{macros/macro}

\definecolor{defaultred}{HTML}{D32F2F}   
\definecolor{solventgreen}{HTML}{66BB6A} 
\definecolor{regblue}{HTML}{1E88E5}      
\definecolor{regfill}{HTML}{E3F2FD}
\definecolor{shock}{HTML}{78909C}        
\definecolor{shockfill}{HTML}{ECEFF1}
 
\tikzset{
  bank/.style={circle, minimum size=6.4mm, inner sep=0pt, font=\small\bfseries},
  default/.style={bank, fill=defaultred, text=white},
  solvent/.style={bank, fill=solventgreen, text=black},
  ext/.style={circle, minimum size=5.6mm, inner sep=0pt, draw=black!70, fill=white, font=\small\bfseries},
  pay/.style={-{Stealth[length=2mm]}, line width=0.8pt, black},  
  closed/.style={pay, dashed, black!55},                          
  inject/.style={-{Stealth[length=1.6mm]}, densely dotted, line width=0.7pt, regblue},
  hit/.style={-{Stealth[length=1.6mm]}, densely dotted, line width=0.7pt, shock},
}

\begin{document}

\maketitle
\thispagestyle{empty}
\pagestyle{empty}


\begin{abstract}
Systemic financial crises require central regulators to inject emergency liquidity into interconnected financial networks in real time, despite uncertainty about future liabilities and external shocks. We study this sequential intervention problem using a discrete-time model of financial shortfall dynamics. In this model, injected liquidity reduces the shortfall of the targeted institution and, if that institution is in default, propagates to its creditors through the network's routing structure. Since default status depends on the current state, the resulting dynamics are nonlinear. We show that full actuation allows a change of variables that transforms these dynamics into a linear time-invariant system, with the state-dependent network structure captured by a time-varying quadratic cost. Treating disturbances as bounded and nonstochastic, we formulate the regulator's problem as an online nonstochastic control problem. We then employ a gradient perturbation controller with stabilizing gains computed in closed form from the current network and establish that these time-varying gains ensure exponential stability. 
Finally, we prove a regret bound of $\Oh(\sqrt{T}\log T+V_T)$ against a strong benchmark combining the clairvoyant Riccati gains with the best disturbance-action controller in hindsight, where $T$ denotes the time horizon and $V_T$ is the total variation of the network, measuring the cumulative changes in its structure over time.
\end{abstract}


\input{sections/network-intro}

\input{sections/network-model}
\input{sections/network-online-control}
\input{sections/network-results}
\input{sections/network-conclusion}

\bibliographystyle{IEEEtran}
\bibliography{references-network}




\appendices
\input{appendices/ap-proofs}






\end{document}

%% file: macros/macro.tex
\DeclareMathOperator*{\argmin}{\arg\!\min}

\newcommand{\mc}{\mathcal}

\DeclarePairedDelimiter{\abs}{\lvert}{\rvert}
\DeclarePairedDelimiter{\norm}{\lVert}{\rVert}
\DeclarePairedDelimiterX{\inner}[2]{\langle}{\rangle}{#1,\, #2}
\def\R{\mathbb{R}}
\DeclarePairedDelimiterX{\EXPinner}[1]{\lbrack}{\rbrack}{#1}
\NewDocumentCommand{\EXP}{s m}{%
  \mathbb{E}\IfBooleanTF{#1}{\EXPinner*{#2}}{\EXPinner{#2}}%
}
\DeclarePairedDelimiterX{\EXPCinner}[2]{\lbrack}{\rbrack}{#1\,\delimsize\vert\,#2}
\NewDocumentCommand{\EXPC}{s m m}{%
  \mathbb{E}\IfBooleanTF{#1}{\EXPCinner*{#2}{#3}}{\EXPCinner{#2}{#3}}%
}
\DeclarePairedDelimiterX{\VARinner}[1]{\lparen}{\rparen}{#1}
\NewDocumentCommand{\VAR}{s m}{%
  \text{Var}\IfBooleanTF{#1}{\VARinner*{#2}}{\VARinner{#2}}%
}
\DeclarePairedDelimiterX{\PRinner}[1]{\lparen}{\rparen}{#1}
\NewDocumentCommand{\PR}{s m}{%
  \mathbb{P}\IfBooleanTF{#1}{\PRinner*{#2}}{\PRinner{#2}}%
}
\DeclarePairedDelimiterX{\PRCinner}[2]{\lparen}{\rparen}{#1\,\delimsize\vert\,#2}
\NewDocumentCommand{\PRC}{s m m}{%
  \mathbb{P}\IfBooleanTF{#1}{\PRCinner*{#2}{#3}}{\PRCinner{#2}{#3}}%
}
\DeclarePairedDelimiterX{\INDinner}[1]{\lparen}{\rparen}{#1}
\NewDocumentCommand{\IND}{s m}{%
  \mathbb{I}\IfBooleanTF{#1}{\INDinner*{#2}}{\INDinner{#2}}%
}
\newcommand{\tp}{\mathsf{T}}
\NewDocumentCommand{\onevector}{g}{%
  \IfNoValueTF{#1}%
    {\mathbf{1}}%
    {\mathbf{1}^{#1}}%
}
\NewDocumentCommand{\onematrix}{gg}{%
  \IfNoValueTF{#1}%
    {\mathbf{1}}%
    {\mathbf{1}^{#1 \times #2}}%
}

\newcommand{\Reg}[1]{\mathrm{Reg}_{\mathrm{{#1}}}}

\newcommand{\proj}{\operatorname*{Proj}}
\newcommand{\graph}{\mathcal{G}}

\newcommand{\edgeset}{\mathcal{E}}
\newcommand{\Oh}{\mathcal{O}}
\def\D{\Delta}

\def\g{\gamma}
\def\l{\lambda}

\def\r{\rho}

\providecommand{\given}{}
\DeclarePairedDelimiterX{\set}[1]{\{}{\}}{%
  \renewcommand{\given}{\nonscript\;\delimsize\vert\nonscript\;\mathopen{}} #1%
} 


%% file: sections/network-intro.tex
\section{Introduction}
\label{sec:network-intro}

The 2007--2008 global financial crisis showed how the failure of major institutions can trigger cascading defaults through networks of interbank liabilities, and the COVID-19 pandemic in 2020 showed how quickly an external shock can freeze credit markets and drain liquidity across asset classes. In both episodes, central banks and governments had to intervene on an unprecedented scale. 
In a financial network, institutions are linked by contractual obligations such as loans and derivatives, so when one institution fails to meet its obligations, the shortfall propagates to its creditors and may trigger further defaults. Central regulators are therefore responsible for the stability of the system as a whole. Rather than settling individual interbank obligations, which is the role of clearinghouses and payment systems, they monitor the aggregate health of the network and intervene when systemic disruptions threaten it. Their tools include emergency liquidity provision as lenders of last resort, capital injections, regulatory requirements such as stress testing, and fiscal stimulus; we focus on the first. Providing emergency liquidity requires deciding how much to inject, into which institutions, and at what pace, under significant uncertainty about the evolution of interbank liabilities and external shocks. This sequential allocation problem under uncertainty is the focus of this paper.

\subsection{Related Work}

The mathematical study of financial clearing originates with the static model of Eisenberg and Noe~\cite{eisenberg2001systemic}, in which defaulted banks repay their creditors pro rata and a unique clearing payment vector exists under mild conditions. Building on this model, prior work has optimized clearing beyond the pro-rata rule~\cite{calafiore2021optimal,calafiore2024optimal}, studied decentralized clearing based on local information~\cite{csoka2018decentralized} and network compression that reduces gross exposures without altering net positions~\cite{amini2023optimal}, and designed budget-constrained interventions via mixed-integer programming~\cite{ahn2019optimal}, threat indices~\cite{demange2018contagion}, and influence maximization~\cite{klages2022optimal}. Static analyses have also incorporated discrete bailouts~\cite{papachristou2022allocating}, multiple illiquid assets~\cite{feinstein2019obligations}, fire sales~\cite{feinstein2023interbank}, and endogenous network formation~\cite{jalan2024incentive}, and they have bounded contagion risk with node-level metrics~\cite{glasserman2015how,glasserman2016contagion} and reconstructed missing links~\cite{bardoscia2021physics} when the network topology is only partially observed.

Dynamic extensions capture how crises unfold over time. Continuous-time models treat banks as tanks of fluid that reach a clearing vector in finite time~\cite{sonin2025continuous}, measure default intensity through a time-to-crisis index~\cite{chen2021financial}, and separate short-term cash from long-term capital to distinguish illiquidity from insolvency~\cite{banerjee2025dynamic}. Discrete-time models clear liabilities sequentially and roll unpaid obligations forward; they accommodate multiple maturities~\cite{kusnetsov2019interbank}, allow banks to keep operating after pseudo-defaults with clearing payments computed by linear programming~\cite{calafiore2022control,calafiore2023clearing}, cast multi-period clearing as convex optimal control~\cite{barratt2023multi}, model stochastic cascading failures~\cite{ramirez2023stochastic,stella2024cascading}, and allocate remediation resources sequentially as Markov decision processes with fairness constraints~\cite{papachristou2023dynamic,papachristou2024optimal}. A multi-layer model further captures panic-driven bank runs and uses optimal control to set liquidity requirements that mitigate default risk~\cite{bi2024multi}. Our work belongs to this dynamic line but takes a complementary perspective. Instead of designing the clearing mechanism, we study a central regulator who sequentially decides how much emergency liquidity to inject, under shocks that are neither stochastic nor predictable. This shifts the focus from the micro-level clearing of individual liabilities to the macro-level design of intervention policies. To this end, we draw on online nonstochastic control~\cite{agarwal2019online,hazan2020nonstochastic,simchowitz2020improper}, which provides regret guarantees against adversarial disturbances.

\subsection{Contributions}

The main contributions of this paper are as follows.

First, we propose a dynamic model of liquidity intervention in which injected liquidity reduces the shortfall of the targeted institution and, if that institution is in default, flows to its creditors. This flow is governed by an obligation indicator matrix that encodes the default status of institutions and a routing matrix.
Although the resulting dynamics are nonlinear, the system is fully actuated, allowing us to introduce a change of variables that transforms the dynamics into a linear time-invariant (LTI) system, with the state-dependent network structure absorbed into a time-varying quadratic cost.
The optimal intervention policy in hindsight is then characterized by a Riccati recursion and serves as a clairvoyant benchmark.

Second, we formulate the regulator's problem as an online nonstochastic control problem and apply the gradient perturbation controller (GPC)~\cite{agarwal2019online}, with stabilizing gains computed in closed form from the current network.
We show that these time-varying gains guarantee exponential stability, a property that does not generally hold for time-varying stabilizing gains.

Finally, we establish a regret bound of $\Oh(\sqrt{T}\log T + V_T)$ for the proposed online algorithm relative to a benchmark combining the clairvoyant Riccati gains with the best disturbance-action controller in hindsight, where $V_T$ denotes the total variation of the network. Consequently, the regret is sublinear whenever $V_T = o(T)$.

\subsection{Organization and Notation}

The remainder of this paper is organized as follows. Section~\ref{sec:network-model} introduces the model and its LTI reformulation, Section~\ref{sec:network-online-control} presents the online algorithm, and Section~\ref{sec:network-main-results} provides the regret analysis. Section~\ref{sec:network-conclusion} concludes the paper.
Omitted proofs are provided in the appendices.

\noindent
{\bf Notation:} We let $\R$ and $\R_+$ denote the sets of real and nonnegative real numbers, respectively.
For any positive integer $n$, we define $[n] \coloneqq \{1, \ldots, n\}$ and $[n]_{0} \coloneqq \{0, 1, \ldots, n\}$.
For a vector $x$, we use $[x]_i$ to denote its $i$-th element, and for a matrix $A$, we use $[A]_{ij}$ to denote its $(i,j)$-th entry.
Unless otherwise specified, $\norm{\cdot}$ denotes the Euclidean norm for vectors and the spectral norm for matrices.

%% file: sections/network-model.tex
\section{Model and Problem Formulation}
\label{sec:network-model}

In this section, we model the evolution of financial shortfalls in the network as a discrete-time dynamical system, replacing traditional static settlement models with a forward-looking state-space framework, and we formulate the regulator's intervention problem. 
By evaluating the network at discrete clearing intervals $t\in[T]$, we capture the aggregate effects of financial shortfalls, exogenous market shocks, and centralized liquidity interventions.

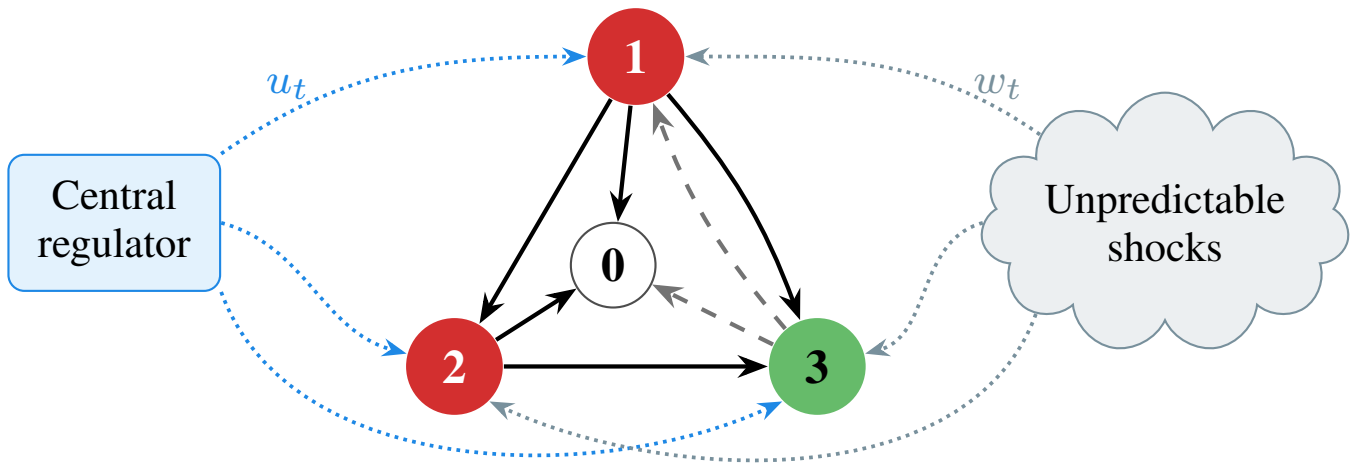
\begin{figure}
    \centering
    \begin{tikzpicture}
    \node[default] (b1) at (3.65,2.55) {1};
    \node[default] (b2) at (2.45,0.5) {2};
    \node[solvent] (b3) at (4.85,0.5) {3};
    \node[ext]     (n0) at (3.5,1.17) {0};
    \node[rounded corners=3pt, draw=regblue, fill=regfill, align=center, font=\footnotesize,
          minimum width=14mm, minimum height=9mm] (reg) at (0.2,1.45) {Central\\regulator};
    \node[cloud, cloud puffs=11, aspect=1.75, draw=shock, fill=shockfill, align=center,
          font=\footnotesize, inner sep=0pt, minimum width=18mm, minimum height=11mm]
          (cl) at (7.15,1.45) {Unpredictable\\shocks};
    \draw[pay]    (b1) -- (b2);
    \draw[pay]    (b1) to[bend left=10] (b3);
    \draw[closed] (b3) to[bend left=10] (b1);
    \draw[pay]    (b2) -- (b3);
    \draw[pay]    (b1) -- (n0);
    \draw[pay]    (b2) -- (n0);
    \draw[closed] (b3) -- (n0);
    \draw[inject] (reg.north east) to[out=35,in=180] (b1);
    \draw[inject] (reg.east) to[out=-15,in=165] (b2);
    \draw[inject] (reg.south east) to[out=-70,in=-155,looseness=0.9] (b3.south west);
    \node[font=\footnotesize, text=regblue] at (1.35,2.35) {$u_t$};
    \draw[hit] (cl.north west) to[out=145,in=0] (b1);
    \draw[hit] (cl.west) to[out=195,in=15] (b3);
    \draw[hit] (cl.south west) to[out=-110,in=-25,looseness=0.9] (b2.south east);
    \node[font=\footnotesize, text=shock] at (6.05,2.35) {$w_t$};
    \pgfresetboundingbox
    \path (reg.west |- 0,-0.35) rectangle (cl.east |- b1.north);
    \end{tikzpicture}    
    \caption{A network of 3 banks, all of which owe liabilities to external entities (node 0). Banks 1 and 2 are in default (red) and pass injected liquidity on to their creditors; bank 3 is solvent (green), so its outgoing edges are inactive (dashed). The regulator injects liquidity $u_t$, and the banks are hit by unpredictable shocks $w_t$.}
    \label{fig:network-illustration}
\end{figure}

We consider a network of $n$ nodes representing financial institutions (e.g., banks or entities). The banks and their interbank liabilities are represented by a directed graph $\graph \equiv ([n], \edgeset)$ where each bank $i$ is modeled as a node, and the liability owed by $i$ to $j$ is represented by an arc $(i,j) \in \edgeset$.
Moreover, we define a fictitious sink node $0$ to represent the collection of all entities outside the network and use $\graph_0 \equiv ([n]_0, \edgeset_0)$ to describe the interbank liabilities including the external entity.
Following \cite{eisenberg2001systemic,glasserman2015how,calafiore2022control,calafiore2023clearing,calafiore2024optimal}, we assume that node $0$ has no liabilities to the banks $[n]$, and no bank has liabilities to itself.
Fig.~\ref{fig:network-illustration} illustrates a network of three banks and node~0, along with their interbank liabilities, the regulator's liquidity injections, and unpredictable shocks, which we formalize in Section~\ref{sec:network-dynamics}.

\subsection{Shortfall Dynamics}
\label{sec:network-dynamics}

The dynamical system governing the clearing mechanism is formulated as follows.
Let $x_t \in \R^n$ denote the state vector representing the financial shortfalls of the $n$ banks in the network $\graph$ at the beginning of clearing period $t$. A positive component $[x_t]_i > 0$ indicates that bank $i$ is in default and cannot fully meet its obligations, whereas a nonpositive component $[x_t]_i \leq 0$ indicates that bank $i$ is solvent and has a capital buffer.
Upon observing the state $x_t$, a central regulator injects emergency liquidity $u_t \in \R^n$ into the network $\graph$ to help banks clear their debts. Banks in default use the injected liquidity to repay their creditors and partially settle their outstanding liabilities.
Let $z_t(u_t) \in \R^n$ denote the systemic reduction in financial shortfalls resulting from the liquidity injection and subsequent liability clearing.
During period $t$, new interbank liabilities are generated, represented by $L_t \in \R_+^{n\times(n+1)}$, where $[L_t]_{ij}$ denotes the new liability incurred by $i \in [n]$ to $j \in [n]_0$ during that period.
Since $\graph$ has no self-loops, $[L_t]_{ii} = 0$ for all $i \in [n]$ and $t \in [T]$. In addition, banks receive cash flows from external entities that are not part of the network $\graph$ or experience financial shocks that result in losses, and we let $c_t \in \R^n$ denote these instantaneous external cash flows. 
The discrete-time state transition from $t$ to $t+1$ is formulated as
\begin{equation*}
    x_{t+1} = x_t - z_t(u_t) + w_t,\quad w_t\coloneqq L_t \onevector - c_t,\quad \forall t\in [T] ,
\end{equation*}
where $\onevector$ is the all-ones vector.

To maintain the stability of the financial network, the central regulator must protect the market against disruptions caused by black swan events: extremely rare and unpredictable events with potentially severe or catastrophic consequences.
Such events typically fall outside the range of conventional expectations.
Motivated by this, we consider a general yet conservative setting in which we make no probabilistic assumptions about $(L_t: t\in [T])$ and $(c_t: t \in [T])$, nor do we assume that the controller can predict their future values from historical observations.
Accordingly, following the nonstochastic control literature~\cite{agarwal2019online,hazan2020nonstochastic,simchowitz2020improper,gradu2023adpative,chang2024regret}, we impose the following assumption.
\begin{assumption}
\label{ass:network-nonstochastic}
The disturbances $(w_t)_{t=1}^T$ are nonstochastic and bounded, i.e., $\max_{t\in [T]} \norm{w_t} \leq W$ for some $W\ge 0$.
\end{assumption}

\subsection{Liquidity Routing}

Next, we introduce the liquidity routing mechanism for shortfall reduction. Crucially, the routing of injected liquidity through this network is governed by two matrices: the obligation indicator matrix $\Lambda_t$ and the routing matrix $\Pi_t$. 
First, the routing depends on a node's solvency status. If a bank is in default, it is legally obligated to use emergency funds to pay its creditors. If a node is solvent, it has no unpaid immediate obligations and simply absorbs incoming funds into its surplus.
To capture this conditional routing, we define an obligation indicator matrix $\Lambda_t \in \{0, 1\}^{n \times n}$ as a diagonal matrix where
\begin{equation*}
[\Lambda_t]_{ii} = 
\begin{cases} 
    1, & \text{if } [x_t]_i > 0; \quad \text{(Passes funds to creditors)} \\ 
    0, & \text{if } [x_t]_i \leq 0. \ \quad \text{(Absorbs funds into buffer)}
\end{cases}
\end{equation*}
Second, the financial links between the banks are governed by a routing matrix $\Pi_t \in [0,1]^{n\times n}$, which is set by a routing rule (e.g., proportional to each bank’s outstanding liabilities) or reported to the regulator by a clearinghouse.
The routing matrix $\Pi_t$ is row-substochastic, and each element $[\Pi_t]_{ij}$ represents the proportion of $i$'s payment to $j$.
We also have $[\Pi_t]_{ii} = 0$ for all $i \in [n]$, and the remaining $1 - \sum_{j=1}^n [\Pi_t]_{ij}$ is the proportion of $i$'s payment to node $0$.
We assume that this remaining proportion is bounded away from zero.
\begin{assumption}
\label{ass:network-routing}
There exists $\theta\in[0,1)$ such that $\sum_{j=1}^n[\Pi_t]_{ij}\leq \theta$ for all $i\in[n]$ and $t\in[T]$.
\end{assumption}

Assumption~\ref{ass:network-routing} requires each bank to route at least a fraction $1-\theta$ of its cleared liabilities to entities outside the network. The constant $\theta$ measures the degree of network closure and controls the conditioning of the system (Lemma~\ref{lem:network-Binv}).

When a defaulted bank $i$ ($[\Lambda_t]_{ii}=1$) receives emergency liquidity $[u_t]_i$, the injected funds immediately reduce its shortfall. Bank $i$ then uses these funds to pay its creditors according to row $i$ of the routing matrix $\Pi_t$, thereby further reducing their shortfalls or increasing their surpluses. This results in a one-hop spread of the injected liquidity.
In contrast, when injected liquidity $[u_t]_j$ reaches a solvent bank $j$ ($[\Lambda_t]_{jj}=0$), the funds are absorbed into its capital surplus.
Therefore, accounting for this one-hop spread of liquidity, the total reduction in the systemic shortfall $z_t$ resulting from the centralized intervention $u_t$ is captured by
\begin{equation}
\label{eq:network-liquidity-reduction}
    z_t(u_t) = (I + \Pi_t^{\tp} \Lambda_t) u_t.
\end{equation}
Consequently, the shortfall evolves as
\begin{equation}
\label{eq:network-dynamics}
    x_{t+1}=x_t-B_tu_t+w_t,\quad B_t\coloneqq I+\Pi_t^{\tp}\Lambda_t,\quad \forall t\in[T],
\end{equation}
where $B_t$ is invertible under Assumption~\ref{ass:network-routing} (see Lemma~\ref{lem:network-Binv}).
We adopt the one-hop model for clarity. Our analysis uses $B_t$ only through the bound in Lemma~\ref{lem:network-Binv}, which follows from Assumption~\ref{ass:network-routing}.
The results therefore hold for any routing rule satisfying Assumption~\ref{ass:network-routing}, including one that depends on past interventions, and they also hold, with the same constant, if defaulted banks pass the funds on for more hops.

\begin{remark}
    The routing mechanism~\eqref{eq:network-liquidity-reduction} can be interpreted as a \emph{valve-pipe-sink} model.
    The obligation indicator matrix $\Lambda_t$ acts as a system of valves, which are open for defaulted banks and closed for solvent banks. The routing matrix $\Pi_t$ acts as a network of pipes that directs the flow of injected liquidity between banks.
    When emergency liquidity is injected, it remains at solvent banks and flows out of defaulted banks.
    Once the liquidity reaches the one-hop neighbors, all valves are closed.
\end{remark}

Although~\eqref{eq:network-dynamics} resembles a linear system, the dynamics are nonlinear because $\Lambda_t$ is determined by the current shortfall $x_t$, which depends on all past injections, while $\Pi_t$ may also depend on past interventions. Consequently, $B_t$ depends on the system trajectory and hence on the regulator's past decisions, making direct optimization over~\eqref{eq:network-dynamics} nonconvex. We next shift this nonlinearity from the dynamics to the cost.

\subsection{Regulator's Objective and LTI Reformulation}
\label{subsec:network-reformulation}

The regulator injects liquidity to reduce shortfalls toward zero while minimizing the amount of liquidity expended. We capture this trade-off through the standard quadratic stage cost $\norm{x_t}^2+\l\norm{u_t}^2$, where $\l>0$. Penalizing $\norm{x_t}^2$ drives defaults ($[x_t]_i>0$) toward zero while also preventing the regulator's funds from accumulating as surpluses ($[x_t]_i<0$). 
Moreover, the quadratic penalties impose a higher cost on large, concentrated shortfalls and liquidity injections than on smaller, more evenly distributed ones.

Since $B_t$ is invertible, we take $v_t\coloneqq -B_t u_t$, the change in shortfall due to the injection, as the decision variable.
At time $t$, the regulator observes $x_t$, and hence $\Lambda_t$, along with $\Pi_t$. Thus, it knows $B_t$ and can implement any $v_t$ by choosing $u_t=-B_t^{-1}v_t$. Under this change of variables, the dynamics~\eqref{eq:network-dynamics} become linear time-invariant (LTI):
\begin{equation}
\label{eq:network-lti}
    x_{t+1} = x_t+v_t+w_t \quad\forall t\in[T],\qquad x_1 = 0.
\end{equation}
The corresponding stage cost becomes
\begin{equation}
\label{eq:network-cost}
    f_t(x_t,v_t)\coloneqq x_t^{\tp} x_t + v_t^{\tp} R_tv_t,\quad
    R_t\coloneqq \l(B_tB_t^\tp)^{-1} \succ 0 .
\end{equation}

The network structure, including its state dependence, is now captured entirely by the cost matrix $R_t$, while the dynamics are independent of it.
We treat $(R_t)_{t=1}^T$ in the same way as the disturbances $(w_t)_{t=1}^T$: \emph{as an arbitrary sequence revealed online, with $R_t$ known at time $t$ but its future values unknown}.
Since $R_t$ may depend on the regulator's past decisions, this sequence can be viewed as being chosen by an adaptive adversary. 
Thus, the regulator's problem reduces to controlling the LTI system~\eqref{eq:network-lti} online under adversarially varying quadratic costs~\eqref{eq:network-cost}. 
Following the standard approach in online optimization, we evaluate performance against the realized sequence. To establish a benchmark, we first formulate the optimal intervention problem in hindsight.

\noindent
{\bf Optimal intervention in hindsight.}
If $(R_t)_{t=1}^T$ and $(w_t)_{t=1}^T$ were known in advance, the regulator would solve
\begin{equation}
\label{eq:network-ocp}
    \begin{aligned}
    J^{\mathrm{opt}}:=\min_{v_1,\dots,v_T\in \R^n}\quad
    &\sum_{t=1}^T f_t(x_t,v_t)+x_{T+1}^\tp x_{T+1} \\
    \text{subject to}\quad
    &x_{t+1} = x_t+v_t+w_t \ \ \forall t\in[T],\\ 
    &x_1 = 0.
    \end{aligned}
\end{equation}
By standard optimal control theory, the optimal intervention is $v_t^*=-K_t^*x_t-k_t^*$, where
\begin{align}
    K_t^*&=(R_t+P_{t+1})^{-1}P_{t+1},\label{eq:network-Kstar}\\
    k_t^*&=(R_t+P_{t+1})^{-1}(P_{t+1}w_t+p_{t+1}),\label{eq:network-kstar}
\end{align}
and $P_t$ and $p_t$ are obtained backward by the Riccati recursion
\begin{align}
    P_t&=I+P_{t+1}-P_{t+1}(R_t+P_{t+1})^{-1}P_{t+1},\label{eq:network-dare-P}\\
    p_t&=(I-K_t^*)^{\tp}(P_{t+1}w_t+p_{t+1}),\label{eq:network-dare-p}
\end{align}
with $P_{T+1}=I$ and $p_{T+1}=0$. 
We note that both the optimal value $J^{\mathrm{opt}}$ and the feedback gains $K_t^*$ depend on future cost matrices and disturbances, so they are not available to the regulator online; the gains $K_t^*$ will serve as the clairvoyant benchmark in Section~\ref{sec:network-online-control}.

%% file: sections/network-online-control.tex
\section{Online Intervention Algorithm}
\label{sec:network-online-control}

The optimal intervention \eqref{eq:network-Kstar}--\eqref{eq:network-kstar} requires the future cost matrices $(R_k)_{k>t}$, or equivalently the future network configurations $(B_k)_{k>t}$, and the future disturbances $(w_k)_{k\geq t}$, none of which the regulator knows at time $t$. 
We therefore evaluate an online policy by its regret: the difference between its cost and that of a benchmark policy chosen in hindsight along the realized trajectory. 
The protocol for online financial intervention (OFI) is as follows. In each round $t\in[T]$, the regulator observes $x_t$ and $B_t$ (and hence $R_t$), chooses $v_t$ based on the history, and implements it by injecting $u_t = -B_t^{-1}v_t$. The disturbance $w_t$ is then revealed, and the state evolves according to~\eqref{eq:network-lti}.

\subsection{Disturbance-Action Control Policies}

To dynamically manage the financial shortfall $x_t$, we employ the disturbance-action controller (DAC), a standard policy class in online nonstochastic control~\cite{agarwal2019online,hazan2020nonstochastic,simchowitz2020improper,minasyan2021online,gradu2023adpative}.

\begin{definition}[DAC policy class]
    Given stabilizing gains $(K_t)_{t=1}^T$, a DAC policy with memory $H$ is specified by parameters $M \coloneqq [M^{[1]} \ldots M^{[H]}]$ and takes the form $v_t = -K_t x_t + \sum_{h=1}^H M^{[h]} w_{t-h}$, where $w_\tau := 0$ for $\tau \leq 0$.
\end{definition}

In this definition, the fixed feedback term $-K_tx_t$ stabilizes the system, while the disturbance-dependent term, whose parameters $M$ are learned online, allows the controller to respond to past shocks.
Directly optimizing the feedback gains generally leads to a nonconvex problem. In contrast, under a DAC policy with fixed gains, the state and action are affine in $M$, making the quadratic cost convex in $M$.
For LTI systems, DAC policies can approximate stable linear feedback policies to arbitrarily high precision by increasing the memory length~\cite{gradu2023adpative}.

\subsection{Stabilizing Gains and the GPC Algorithm}

To learn a DAC policy online, we deploy an online learning algorithm that learns and updates the value of $M$ adaptively. 
In round $t$, the online algorithm implements a feedback gain $\hat{K}_t$ and parameters $\hat{M}_t \coloneqq [\hat{M}_t^{[1]} \ldots \hat{M}_t^{[H]}]$. The gain $\hat{K}_t$ is computed from the current cost matrix alone: assuming that all future cost matrices equal $R_t$ and that the horizon is infinite, it solves the stationary Riccati equation
\begin{equation}
\label{eq:network-stationary-riccati}
    \hat{K}_t = (R_t + \hat{P}_t)^{-1} \hat{P}_{t}, \ \hat{P}_t = I + \hat{P}_t - \hat{P}_t(R_t + \hat{P}_t)^{-1} \hat{P}_t,
\end{equation}
whose closed-form solution is given as follows.

\begin{proposition}
\label{prop:network-online-linear-controller}
    $\hat{P}_t$ and $\hat{K}_t$ have the following expressions:
    \begin{equation}\label{eq:network-P-hat} 
        \hat{P}_t = \frac{1}{2} \left( I + \sqrt{I + 4 R_t} \right), \quad
        \hat{K}_t = \hat{P}_t^{-1} .
    \end{equation}
\end{proposition}

By Proposition~\ref{prop:network-online-linear-controller}, each matrix $I-\hat{K}_t = I-\hat{P}_t^{-1}$ is symmetric with eigenvalues in $[0,1)$, so each gain is individually stabilizing.
However, this alone does not guarantee stability under time-varying gains, since products of stable matrices need not be stable~\cite{qu2021stable}. 
In our setting, symmetry ensures that the spectral norm of each factor equals its spectral radius. Since these norms are uniformly bounded strictly below one, submultiplicativity guarantees that the norm of their product decays exponentially, establishing uniform exponential stability.

\begin{lemma}[Uniform exponential decay]\label{lem:network-exp-decay}
Suppose that Assumption~\ref{ass:network-routing} holds and let
\begin{equation*}
    \g \coloneqq \frac{\sqrt{(1-\theta)^2+4\l n}-(1-\theta)} {\sqrt{(1-\theta)^2+4\l n}+(1-\theta)} \in (0,1).
\end{equation*}
Then for any $1 \leq s \leq t \leq T$,
\begin{equation*}
    \norm[\big]{(I-\hat{K}_t)(I-\hat{K}_{t-1})\cdots(I-\hat{K}_s)}\leq \g^{t-s+1}.
\end{equation*}
\end{lemma}

Thus, in the absence of disturbances, the closed-loop state decays exponentially at a rate independent of variations in the network. This uniform exponential stability is the key property of the stabilizing gains in our analysis (Lemma~\ref{lem:network-gpc}).

To learn the parameters $M$, we employ the gradient perturbation controller (GPC) algorithm introduced in~\cite{agarwal2019online}, which achieves $\Oh(\sqrt{T}\log T)$ regret for LTI systems with adversarial disturbances and convex costs.
At each round $t$, GPC applies
\begin{equation}
\label{eq:network-online-dac}
    v_t = - \hat{K}_t x_t + \sum_{h=1}^H \hat{M}_t^{[h]} w_{t-h},
\end{equation}
and updates $\hat{M}_t$ by projected gradient on the surrogate loss $$\tilde{f}_t(M)\coloneqq f_t(\tilde{x}_t(M), \tilde{v}_t(M)),$$ where $\tilde{x}_t(M)$ and $\tilde{v}_t(M)$ are the counterfactual state and action at time $t$ that would have resulted from starting at $\tilde{x}_{t-H} = 0$ and applying the gains $\hat{K}_{\tau}$ with parameters $M$ for $\tau = t-H,\ldots,t$. Since $\tilde{x}_t(M)$ and $\tilde{v}_t(M)$ are affine in $M$, $\tilde{f}_t$ is convex. The projection is onto the convex set
\begin{equation*}
    \mc{M} \coloneqq \set*{[M^{[1]} \ \ldots \ M^{[H]}] \given \norm{M^{[h]}} \leq \gamma^h \quad \forall h \in [H]} ,
\end{equation*}
a common choice in DAC policy learning~\cite{agarwal2019online,hazan2020nonstochastic,gradu2023adpative}.
Algorithm~\ref{alg:network-gpc} summarizes the procedure.

For any gains $(K_t)_{t=1}^T$ and parameters $(M_t)_{t=1}^T$, let
\begin{equation*}
\begin{aligned}
    J((K_t, M_t)_{t=1}^T)&\coloneqq \sum_{t=1}^T f_t(x_t, v_t)  + x_{T+1}^{\tp} x_{T+1} \\
        \text{subject to} \quad &x_{t+1} = x_t+v_t+w_t \ \ \forall t\in[T], \ x_1 = 0, \\
        & v_t = -K_t x_t + \sum_{h=1}^H M_t^{[h]} w_{t-h} \quad \forall t\in [T] ,
\end{aligned}
\end{equation*}
denote the cost incurred by $(K_t,M_t)_{t=1}^T$ along the realized sequences $(R_t)_{t=1}^T$ and $(w_t)_{t=1}^T$, and write $J((K_t)_{t=1}^T, M)$ whenever $M_t = M$ for all $t\in [T]$.
Algorithm~\ref{alg:network-gpc} thus incurs $J((\hat{K}_t, \hat{M}_t)_{t=1}^T)$.

\begin{algorithm}[t]
\caption{Gradient Perturbation Controller (GPC) for Online Financial Intervention}
\label{alg:network-gpc}
\begin{algorithmic}[1]
\Require Memory length $H$, learning rate $\eta$, initial parameter $\hat{M}_1 \in \mc{M}$.
\For{$t = 1, 2, \ldots, T$}
    \State Observe $x_t$ and $B_t$; compute $R_t$ by~\eqref{eq:network-cost} and $\hat{K}_t$ by~\eqref{eq:network-P-hat}.
    \State Choose $v_t$ by~\eqref{eq:network-online-dac} and inject $u_t = -B_t^{-1}v_t$.
    \State Observe $w_{t}$.
    \State Form the surrogate loss $\tilde{f}_t(M)\!=\!f_t(\tilde{x}_t(M), \tilde{v}_t(M))$.
    \State Set $\hat{M}_{t+1}=\proj_{\mc{M}}\big(\hat{M}_t - \eta \nabla \tilde{f}_{t}(\hat{M}_t)\big)$.
\EndFor
\end{algorithmic}
\end{algorithm}

\subsection{Benchmark and Regret}

The benchmark combines the clairvoyant gains~\eqref{eq:network-Kstar} with the optimal disturbance-action parameters chosen in hindsight. Let $M^* \in \argmin_{M\in \mc{M}} J((K^*_t)_{t=1}^T, M)$ be the optimal disturbance-action parameter in hindsight, given the clairvoyant gains $(K^*_t)_{t=1}^T$. We define the regret as
\begin{equation}
\label{eq:network-regret}
    \Reg{OFI} \coloneqq \underbrace{J((\hat{K}_t,\hat{M}_t)_{t=1}^T)}_{\text{incurred cost}} - \underbrace{J((K_t^*)_{t=1}^T, M^*)}_{\text{benchmark cost}} .
\end{equation}

The benchmark is strong because its gains $K_t^*$ depend on all future cost matrices, whereas the online gains $\hat{K}_t$ depend only on the current matrix $R_t$.
The disturbance-action term replaces $k_t^*$ in~\eqref{eq:network-kstar}, which anticipates future shocks, with a term that responds only to past shocks, since future disturbances are generally unpredictable.
Although computing $K_t^*$ requires knowledge of the future matrices $(B_k)_{k>t}$, the online gain $\hat{K}_t$ closely approximates $K_t^*$ when the network varies slowly.

%% file: sections/network-results.tex
\section{Main Result and Regret Analysis}
\label{sec:network-main-results}

This section presents our main result, which bounds the regret~\eqref{eq:network-regret}, followed by its proof.
Let
\[
V_T \coloneqq \sum_{t=1}^{T-1} \norm{B_{t+1}-B_t}
\]
denote the total variation of the network over the horizon.

\begin{theorem}
\label{thm:network-main}
Suppose Assumptions~\ref{ass:network-nonstochastic} and \ref{ass:network-routing} hold and the online Algorithm~\ref{alg:network-gpc} is executed with $H = \Theta(\log T)$ and $\eta = \Theta(1/\sqrt{T})$. Then,
\begin{equation*}
    \Reg{OFI} = \Oh\big(\sqrt{T}\log T + V_T\big),
\end{equation*}
where the constants hidden in $\Theta(\cdot)$ and $\Oh(\cdot)$ depend only on $\l$, $\theta$, $n$, and $W$.
In particular, the regret is sublinear whenever $V_T=o(T)$.
\end{theorem}
\begin{proof}
Define
\begin{equation*}
    \beta \coloneqq \frac{\sqrt{n}}{1 - \theta},\qquad
    G \coloneqq \l \beta^2 = \frac{\l n}{(1 - \theta)^2},
\end{equation*}
so that, by Lemma~\ref{lem:network-Binv}, we have $\norm{B_t^{-1}} \leq \beta$ and $\norm{R_t} = \l \norm{B_t^{-1}}^2 \leq G$ for all $t \in [T]$.
Let $\hat{M}^* \in \argmin_{M \in \mc{M}} J((\hat{K}_{t})_{t=1}^T, M)$ denote the optimal DAC parameter in hindsight for the online gains.

The proof relies on two lemmas. The first establishes the regret guarantee for GPC. Although the GPC analysis in~\cite{agarwal2019online} assumes a fixed stabilizing gain, it relies on the gain only through its boundedness and the exponential decay of products of closed-loop matrices. In our setting, $\norm{\hat{K}_t} \leq 1$ since $\hat{K}_t = \hat{P}_t^{-1}$ and $\hat{P}_t \succeq I$, while Lemma~\ref{lem:network-exp-decay} establishes the required exponential decay. Thus, the same analysis extends to the time-varying gains $(\hat{K}_t)_{t=1}^T$, and we have
\begin{lemma}[Regret of GPC, {\cite[Theorem 5.1]{agarwal2019online}}]
\label{lem:network-gpc}
    Under the same conditions as Theorem~\ref{thm:network-main}, it holds that
    \begin{equation*}
        J((\hat{K}_t,\hat{M}_t)_{t=1}^T) - J((\hat{K}_{t})_{t=1}^T, \hat{M}^*)= \Oh\big( \sqrt{T} \log T\big),
    \end{equation*}
    where $\Oh(\cdot)$ hides constants that depend on $\l$, $\theta$, $n$, and $W$.
\end{lemma}

The second lemma bounds the additional cost of using the myopic gains $(\hat{K}_t)_{t=1}^T$ instead of the clairvoyant gains $(K^*_t)_{t=1}^T$, for any fixed DAC parameter $M$.

\begin{lemma}[Cost of the myopic gains]
\label{lem:network-gap}
Suppose Assumptions~\ref{ass:network-nonstochastic} and~\ref{ass:network-routing} hold. Then, for every $M\in\mc{M}$,
\begin{equation*}
    J((\hat{K}_t)_{t=1}^T,M) - J((K^*_t)_{t=1}^T,M) \!\leq\! C_G W^2 \big(2\l\beta^3 V_T + \sqrt{G}\big) ,
\end{equation*}
where the constant $C_G$, specified in Appendix~\ref{ap:network-aux-lemmas}, depends only on $\l$, $\theta$, and $n$.
\end{lemma}

Since $J((\hat{K}_t)_{t=1}^T,\hat{M}^*)\leq J((\hat{K}_t)_{t=1}^T,M^*)$ by the optimality of $\hat{M}^*$, we can decompose the regret as
\begin{align*}
    \Reg{OFI} \leq
    & \big[J((\hat{K}_t,\hat{M}_t)_{t=1}^T) - J((\hat{K}_t)_{t=1}^T, \hat{M}^*)\big] \\
    & + \big[J((\hat{K}_{t})_{t=1}^T, M^*) - J((K_t^*)_{t=1}^T, M^*)\big].
\end{align*}
The first term is bounded by $\Oh(\sqrt{T}\log T)$ according to Lemma~\ref{lem:network-gpc}, while Lemma~\ref{lem:network-gap} bounds the second by $C_G W^2(2\l\beta^3V_T+\sqrt{G})$. Since the latter contains a constant term independent of $T$, which can be absorbed into the first bound, we obtain the claimed regret guarantee.
\end{proof}

\begin{remark}\label{rem:network-interp}
The bound in Theorem \ref{thm:network-main} captures two sources of regret. The term $\sqrt{T}\log T$ accounts for the cost of learning the disturbance response and is inherited from the GPC algorithm. The term $V_T$ captures the cost of using the myopic gain $\hat K_t$, which depends only on the current network, instead of the clairvoyant gain $K^*_t$, which requires knowledge of all future $B_t$. A residual cost persists even when the network is static, since $\hat K_t$ does not account for the finite horizon. However, this cost is bounded independently of $T$ and is absorbed into the first term.
Moreover, since $B_{t+1}-B_t = (\Pi_{t+1}-\Pi_t)^{\tp} \Lambda_{t+1} + \Pi_t^{\tp} (\Lambda_{t+1}-\Lambda_t)$, we have $V_T \leq \sum_{t=1}^{T-1} \big(\norm{\Pi_{t+1}-\Pi_t} + \theta\sqrt{N_t} \big)$, where $N_t$ denotes the number of banks whose default status changes between times $t$ and $t+1$. Thus, the regret remains small when routing changes gradually and changes in default are infrequent.
\end{remark}

%% file: sections/network-conclusion.tex
\section{Conclusion}
\label{sec:network-conclusion}

This paper studied dynamic liquidity intervention in financial networks subject to unpredictable shocks. Exploiting full actuation, we transformed the nonlinear shortfall dynamics into an LTI system with adversarially varying quadratic costs, thereby formulating the regulator's problem as an online nonstochastic control problem. By applying GPC with closed-form gains that guarantee uniform exponential stability, we established a regret bound of $\Oh(\sqrt{T}\log T + V_T)$ relative to a benchmark combining clairvoyant Riccati gains with the optimal disturbance-action controller in hindsight.

Although our focus is on financial networks, similar mechanisms arise in other settings. For example, in ride-hailing systems, a driver deployed to an area with unmet demand serves a passenger and subsequently becomes available at the passenger's destination, increasing the supply of drivers there. Similarly, in supply chains with backorders, emergency inventory delivered to a distributor with unfulfilled orders allows it to meet outstanding demand, thereby reducing shortages among its customers.

Future research directions include incorporating practical intervention constraints, such as nonnegative liquidity injections and limited budgets, under which the Riccati-based benchmark is no longer directly applicable. Another direction is to introduce stochastic models of shocks, leading to a Markov decision process with time-varying costs.

%% file: appendices/ap-proofs.tex

\section{Auxiliary Lemmas}
\label{ap:network-aux-lemmas}

Throughout the appendices, we use the following notation and definitions. Let $S_t \coloneqq R_t + P_{t+1}$ for $t\in[T]$, and define, for $1 \leq t \leq s \leq T$,
\begin{align*}
    \Psi_{t,s} & \coloneqq (I - K^*_s) \ldots (I - K^*_{t+1}), \\
    \hat\Phi_{t,s} & \coloneqq (I - \hat{K}_s) \ldots (I - \hat{K}_{t+1}),
\end{align*}
with $\Psi_{t,t} = \hat{\Phi}_{t,t} = I$.
Let $V_T^R \coloneqq \sum_{t=1}^{T-1} \norm{R_{t+1}-R_t}$ denote the total variation of the cost matrices over the horizon.
Recall the constants $\beta$ and $G$ from Section~\ref{sec:network-main-results}, given by 
\begin{equation*}
    \beta \coloneqq \frac{\sqrt{n}}{1 - \theta},\qquad
    G \coloneqq \l \beta^2 = \frac{\l n}{(1 - \theta)^2}.
\end{equation*}
By Lemma~\ref{lem:network-exp-decay}, we have $\g=(\sqrt{1+4G}-1)/(\sqrt{1+4G}+1)$. Moreover, define
\begin{equation*}
    \vartheta \coloneqq \sqrt{\frac{G}{1+G}}, \qquad
    \r \coloneqq \g \vartheta ,
\end{equation*}
so that $\r \leq \g < 1$ and $\vartheta < 1$.
Finally, let
\begin{align*}
    \kappa_G & \coloneqq \frac{\g}{1-\g} + \frac{(1+G)^{3/2}}{1-\vartheta}, \\
    C_G & \coloneqq \frac{\g(1+2G)\sqrt{1+G}}{(1-\g)^2(1-\r)} \left(2\kappa_G+\frac{\g G}{(1-\g)^2}\right).
\end{align*}
All these constants depend only on $\l$, $n$, and $\theta$.

\bigskip
\begin{lemma}[Bounded inverse of $B_t$]
\label{lem:network-Binv}
    Under Assumption~\ref{ass:network-routing}, $B_t$ is invertible and $\norm{B_t^{-1}} \leq \sqrt{n}/(1-\theta)$ for all $t\in [T]$.
\end{lemma}
\begin{proof}
    Since $\Lambda_t$ is diagonal with entries in $\{0,1\}$, each row of $\Lambda_t \Pi_t$ is either zero or the corresponding row of $\Pi_t$. Hence $\norm{\Lambda_t \Pi_t}_\infty \leq \theta < 1$.
    The Neumann series $(I + \Lambda_t \Pi_t)^{-1}=\sum_{k\geq 0}(- \Lambda_t \Pi_t)^k$ therefore converges, and $\norm{(I + \Lambda_t \Pi_t)^{-1}}_\infty \leq 1/(1-\theta)$.
    Using $\norm{A} \leq \sqrt{n}\norm{A}_\infty$ and $\norm{A^\tp} = \norm{A}$, we get $\norm{B_t^{-1}} \leq \sqrt{n}/(1-\theta)$.
\end{proof}

\medskip
\begin{lemma}[Riccati bounds and closed-loop decay]
\label{lem:network-riccati}~

    (a) $I \preceq P_t \preceq (1+G)I$ for all $t\in[T+1]$. Moreover, $I \preceq \hat{P}_t \preceq (1+G)I$ and $\norm{\hat{P}_t-I} \leq \sqrt{G}$ for all $t\in[T]$.
    
    (b) $\norm{\hat{\Phi}_{t,s}} \leq \g^{s-t}$ for all $1 \leq t \leq s \leq T$.
    
    (c) $\norm{\Psi_{t,s}}\leq \sqrt{1+G} \vartheta^{s-t}$ for all $1 \leq t \leq s \leq T$.
\end{lemma}
\begin{proof}
    (a) For $P\succ0$ and $R\succ0$, define
    \begin{equation*}
    F(P,R)\coloneqq I+P-P(R+P)^{-1}P = I+(P^{-1}+R^{-1})^{-1},
    \end{equation*}
    so that~\eqref{eq:network-dare-P} reads $P_t=F(P_{t+1},R_t)$. Since $0\prec(P^{-1}+R^{-1})^{-1}\preceq R$, we have $I\preceq F(P,R)\preceq I+R$. As $P_{T+1}=I$ and $R_t\preceq GI$, induction gives $I\preceq P_t\preceq(1+G)I$ for all $t\in[T+1]$. 
    By~\eqref{eq:network-P-hat}, $\hat{P}_t$ has eigenvalues $\frac{1}{2} \big(1+\sqrt{1+4r_i}\big)$, where the $r_i\in[0,G]$ are the eigenvalues of $R_t$. The other claims follow from $1+4r\le(1+2r)^2$ and
    $1+4r\le(1+2\sqrt{r})^2$.
    
    (b) This follows from Lemma~\ref{lem:network-exp-decay}.
    
    (c) Using $K^*_\tau=S_\tau^{-1}P_{\tau+1}$ from~\eqref{eq:network-Kstar} and expanding,
    \eqref{eq:network-dare-P} can be rewritten as
    \begin{equation*}
    P_\tau=I+(K^*_{\tau})^{\tp} R_{\tau} K^*_{\tau} + (I-K^*_{\tau})^{\tp} P_{\tau+1}(I-K^*_{\tau}).
    \end{equation*}
    All three terms are positive semidefinite. Dropping the middle one and using $I\succeq P_\tau/(1+G)$ from (a),
    \begin{equation*}
    (I-K^*_{\tau})^{\tp} P_{\tau+1}(I-K^*_{\tau}) \preceq P_{\tau}-I \preceq \vartheta^2 P_{\tau}.
    \end{equation*}
    For $x_t \in \R^n$, let $y_s \coloneqq \Psi_{t,s} x_t$. Then $$y_s^{\tp} P_{s+1} y_s \leq \vartheta^2 y_{s-1}^{\tp} P_s y_{s-1},$$ and iterating gives $$\norm{y_s}^2\!\leq\! y_s^{\tp} P_{s+1} y_s \!\leq\! \vartheta^{2(s-t)} x_t^{\tp} P_{t+1}x_t \!\leq\! (1+G) \vartheta^{2(s-t)} \norm{x_t}^2.$$
\end{proof}

\begin{lemma}[Bounded variation propagation]
\label{lem:network-sqrt}
For all $t\in[T-1]$, we have $\norm{\hat{P}_{t+1}-\hat{P}_t} \leq \norm{R_{t+1}-R_t}$.
\end{lemma}
\begin{proof}
    Let $A\succeq a^2 I$ and $B\succeq b^2 I$ for some $a, b>0$, and define $X\coloneqq A^{1/2}$ and $Y\coloneqq B^{1/2}$. Let $u$ be a unit eigenvector of the symmetric matrix $X-Y$ with eigenvalue $\mu$ such that $\abs{\mu}=\norm{X-Y}$. From $A-B=X(X-Y)+(X-Y)Y$, we have $u^{\tp}(A-B)u = \mu (u^{\tp}Xu + u^{\tp}Yu)$, so $\abs{\mu}(a+b) \leq \abs{u^\tp(A-B)u} \leq \norm{A-B}$, and therefore, $\norm{A^{1/2}-B^{1/2}} \leq \norm{A-B}/(a+b)$. Taking $A=I+4R_{t+1}$ and $B=I+4R_t$, for which $a=b=1$, and using~\eqref{eq:network-P-hat} completes the proof. 
\end{proof}

\medskip
\begin{lemma}[Cost-difference identity]
\label{lem:network-cost-diff}
For any input sequence $(v_t)_{t=1}^T$ with states $x_{t+1}=x_t+v_t+w_t$, $x_1=0$,
\begin{align*}
    & \sum_{t=1}^T (x_t^{\tp} x_t + v_t^{\tp} R_t v_t ) + x_{T+1}^{\tp} x_{T+1} \\
    & \quad = J^{\mathrm{opt}} + \sum_{t=1}^T (v_t + K^*_t x_t + k^*_t)^{\tp} S_t (v_t + K^*_t x_t + k^*_t).
\end{align*}
\end{lemma}
\begin{proof}
    Let $V_t(x)$ be the optimal cost-to-go of~\eqref{eq:network-ocp} from state $x$ at time $t$. By standard dynamic programming for linear-quadratic regulator (LQR), $V_t(x)=x^{\tp} P_t x + 2p_t^{\tp} x + c_t$ for some constant $c_t$, with $V_{T+1}(x)=x^{\tp} x$ and $V_1(0)=J^{\mathrm{opt}}$. Moreover,
    \begin{equation*}
    V_t(x) = \min_{v \in \R^n} \big\{ x^{\tp} x + v^{\tp} R_t v + V_{t+1}(x+v+w_t) \big\}
    \end{equation*}
    with the minimum attained at $v_t^* = -K^*_t x - k^*_t$. For fixed $x$, the function inside the minimization is quadratic in $v$ with quadratic part $v^{\tp}(R_t + P_{t+1})v = v^{\tp} S_t v$. A quadratic function with $S_t \succ 0$ equals its minimum value plus $(v-v_t^*)^{\tp} S_t (v - v_t^*)$. Hence, 
    \begin{align*}
        & x^{\tp} x + v^{\tp} R_t v + V_{t+1}(x+v+w_t) \\
        & \quad = V_t(x) + (v + K^*_t x + k^*_t)^{\tp} S_t (v + K^*_t x + k^*_t).
    \end{align*}
    Evaluating at $(x,v)=(x_t,v_t)$, so that $x+v+w_t=x_{t+1}$, and summing over $t\in[T]$, the cost-to-go terms telescope to $V_{T+1}(x_{T+1})-V_1(x_1) = x_{T+1}^{\tp} x_{T+1} - J^{\mathrm{opt}}$, which gives the claim.
\end{proof}

\medskip
\begin{lemma}[Gain mismatch]
\label{lem:network-mismatch}
    Let $E_t\coloneqq \hat{P}_t-P_{t+1}$ and $\D_t\coloneqq \hat{K}_t-K^*_t$ for $t\in[T]$. Then
    \begin{enumerate}
        \item[(a)] $\D_t=S_t^{-1}E_t (I-\hat{K}_t)$, hence $\norm{\D_t}\leq \g\norm{E_t}\leq \g G$;
        \item[(b)] $\norm{E_t}\!\leq\! \sqrt{1+G} \big(\sum_{s=t}^{T-1} \r^{s-t} \norm{R_{s+1}\!-\!R_s}+\sqrt{G} \r^{T-t}\big)$;
        \item[(c)] $\sum_{t=1}^T \norm{\D_t}\leq \dfrac{\g\sqrt{1+G}}{1-\r} \big(V_T^R+\sqrt{G}\big)$.
    \end{enumerate}
\end{lemma}
\begin{proof}
    For any invertible matrices $U$ and $V$,
    \begin{equation*}
        U^{-1}-V^{-1}=U^{-1}(V-U)V^{-1}=V^{-1}(V-U)U^{-1}.
    \end{equation*}
    For $R\succ 0$ and $P\succeq 0$ let $K(P,R)\coloneqq (R+P)^{-1}P = I-(R+P)^{-1}R$, so that $\hat{K}_t = K(\hat{P}_t,R_t)$ and $K^*_t = K(P_{t+1},R_t)$.

    (a) Setting $U=R_t+P_{t+1}$ and $V=R_t+\hat P_t$, we have
        $ \D_t = \big[(R_t+P_{t+1})^{-1} - (R_t+\hat{P}_t)^{-1}\big] R_t = S_t^{-1}E_t(R_t+\hat{P}_t)^{-1}R_t=S_t^{-1}E_t(I-\hat{K}_t).$
    Since $S_t\succeq P_{t+1}\succeq I$, $\norm{S_t^{-1}}\leq 1$, and $\norm{I-\hat{K}_t}\leq \g$ by Lemma~\ref{lem:network-exp-decay}. Finally, $\hat{P}_t$ and $P_{t+1}$ both lie in $[I,(1+G)I]$ by Lemma~\ref{lem:network-riccati}(a), so $\norm{E_t}\leq G$.

    (b) The map $F$ from the proof of Lemma~\ref{lem:network-riccati} can also be written as $F(P,R)=I+R-R(R+P)^{-1}R$. Letting $U=R+Y$ and $V=R+X$ for $X,Y\succ0$, we get
\begin{align*}
F(X,R)&-F(Y,R)=R(R+X)^{-1}(X-Y)(R+Y)^{-1}R \cr 
&=(I-K(X,R))^{\tp}(X-Y)(I-K(Y,R)),
\end{align*}
where we used $I-K(P,R)=(R+P)^{-1}R$ and the symmetry of $R$ and $P$. For $t\leq T-1$, $\hat{P}_{t+1}=F(\hat{P}_{t+1},R_{t+1})$ by~\eqref{eq:network-stationary-riccati}, and $P_{t+1}=F(P_{t+2},R_{t+1})$ by~\eqref{eq:network-dare-P}. Both use the same $R_{t+1}$, so the identity above with $X= \hat{P}_{t+1}$ and $Y= P_{t+2}$ gives $\hat{P}_{t+1} - P_{t+1} = (I-\hat{K}_{t+1})^{\tp} E_{t+1}(I-K^*_{t+1})$. Therefore,  $E_t=(\hat{P}_t - \hat{P}_{t+1}) + (I- \hat{K}_{t+1})^{\tp} E_{t+1}(I-K^*_{t+1})$ for $t\in[T-1]$, and $E_T=\hat{P}_T-I$. Unrolling this recursion, the left factors multiply to $(I-\hat K_{t+1})^\tp\ldots(I-\hat K_s)^\tp=\hat\Phi_{t,s}^\tp$ and the right factors to $(I-K^*_s)\ldots(I-K^*_{t+1})=\Psi_{t,s}$, so
    \begin{equation*}
        E_t= \sum_{s=t}^{T-1} \hat{\Phi}_{t,s}^{\tp} (\hat{P}_s-\hat{P}_{s+1})\Psi_{t,s} + \hat{\Phi}_{t,T}^{\tp} E_T\Psi_{t,T}.
    \end{equation*}
    By Lemma~\ref{lem:network-riccati}(b)--(c), $\norm{\hat{\Phi}_{t,s}} \norm{{\Psi}_{t,s}} \leq \sqrt{1+G} \r^{s-t}$; by Lemma~\ref{lem:network-sqrt}, $\norm{\hat{P}_s-\hat{P}_{s+1}}\leq \norm{R_{s+1}-R_s}$; and by Lemma~\ref{lem:network-riccati}(a), $\norm{E_T}=\norm{\hat{P}_T-I}\leq \sqrt{G}$.

    (c) Summing (b) over $t$ and exchanging the order of summation gives $\sum_{t=1}^T\sum_{s=t}^{T-1} \r^{s-t}\norm{R_{s+1}-R_s}\leq V_T^R/(1-\r)$ and $\sum_{t=1}^T \r^{T-t}\leq 1/(1-\r)$. Combining with (a) completes the proof.
\end{proof}

\medskip
\begin{lemma}[Bounded signals]
\label{lem:network-signals}
Fix $M\in\mc{M}$, let $m_t\coloneqq \sum_{h=1}^H M^{[h]}w_{t-h}$ (with $w_{\tau}=0$ for $\tau\leq 0$), and let $\hat{x}_t$ be the state generated by the policy $((\hat{K}_t)_{t=1}^T,M)$. For all $t\in[T]$,
\begin{align*}
    \norm{m_t} &\leq \frac{\g W}{1-\g}, & 
    \norm{\hat{x}_t} &\leq \frac{W}{(1-\g)^2}, \\
    \norm{k^*_t}& \leq \frac{(1+G)^{3/2}W}{1-\vartheta}, & 
    \norm{m_t+k^*_t} &\leq \kappa_G W.
\end{align*}
\end{lemma}
\begin{proof}
    Since $\norm{M^{[h]}}\leq \g^h$ and $\norm{w_t}\leq W$, $\norm{m_t}\leq W \sum_{h\geq 1}\g^h=\g W/(1-\g)$. The state obeys $\hat{x}_{t+1}=(I- \hat{K}_t)\hat{x}_t+m_t+w_t$ with $\hat{x}_1=0$, so $\norm{\hat{x}_{t+1}}\leq \g\norm{\hat{x}_t}+W/(1-\g)$, which gives $\norm{\hat{x}_t}\leq W/(1-\g)^2$. 
    Next, let $g_t\coloneqq P_{t+1}w_t+p_{t+1}$. By~\eqref{eq:network-dare-p}, $p_{t+1}=(I-K^*_{t+1})^\tp g_{t+1}$, and with $p_{T+1}=0$, unrolling gives $g_t=\sum_{s=t}^{T}\Psi_{t,s}^\tp P_{s+1}w_s$. By Lemma~\ref{lem:network-riccati}(a),(c), $\norm{g_t}\leq (1+G)^{3/2} W \sum_{s\geq t} \vartheta^{s-t} \leq (1+G)^{3/2} W/(1-\vartheta)$. Since $k^*_t=S_t^{-1}g_t$ by~\eqref{eq:network-kstar} and $\norm{S_t^{-1}}\leq 1$, the bound on $k^*_t$ follows, and the last bound is the triangle inequality.
\end{proof}

\section{Omitted Proofs}
\label{ap:network}

\textit{Proof of Proposition~\ref{prop:network-online-linear-controller}:}   
From optimal control theory, $x^{\tp}\hat{P}_t x$ represents the optimal cost-to-go from state $x$ for the infinite-horizon LQR with disturbance-free dynamics $x_{\tau+1} = x_{\tau} + v_{\tau}$ and stage cost $x_{\tau}^{\tp} x_{\tau} + v_{\tau}^{\tp} R_t v_{\tau}$. Since this cost includes the initial stage cost $x^{\tp}x$, we have $\hat{P}_t \succeq I \succ 0$.
Equation~\eqref{eq:network-stationary-riccati} is equivalent to $\hat{P}_t (R_t + \hat{P}_t)^{-1}\hat{P}_t = I$. Multiplying both sides by $\hat{P}_t^{-1}$ on the left and right yields $(R_t + \hat{P}_t)^{-1} = \hat{P}_t^{-2}$, or equivalently, $\hat{P}_t^2 - \hat{P}_t - R_t = 0$.
Thus, $R_t$ is a polynomial in $\hat{P}_t$, implying that the two matrices share an orthonormal eigenbasis. Consequently, each eigenvalue $p$ of $\hat{P}_t$ and the corresponding eigenvalue $r \geq 0$ of $R_t$ satisfy $p^2 - p - r = 0$.
Since $p > 0$ and the other root is nonpositive, we obtain $p = \frac{1}{2}(1 + \sqrt{1+4r})$, which gives the desired expression for $\hat{P}_t$.
Finally, $\hat{K}_t = (R_t + \hat{P}_t)^{-1}\hat{P}_t = \hat{P}_t^{-2}\hat{P}_t = \hat{P}_t^{-1}$.\hfill\QED

\textit{Proof of Lemma~\ref{lem:network-exp-decay}:} 
    By~\eqref{eq:network-P-hat}, $I-\hat{K}_t = I-\hat{P}_t^{-1}$ is symmetric with eigenvalues $\phi(r_i) \coloneqq \frac{\sqrt{1+4r_i}-1}{\sqrt{1+4r_i}+1}$, where the $r_i \geq 0$ are the eigenvalues of $R_t$. The function $\phi$ is increasing, and $\norm{R_t}= \l\norm{B_t^{-1}}^2 \leq \l n/(1-\theta)^2$ by Lemma~\ref{lem:network-Binv}.
    Hence $\norm{I-\hat{K}_t} \leq \phi (\l n/(1-\theta)^2)=\g$, and submultiplicativity gives the bound on the product.
\hfill\QED

\textit{Proof of Lemma~\ref{lem:network-gap}:} 
Fix $M\in\mc{M}$ and let $m_t$ be defined as in Lemma~\ref{lem:network-signals}. Since the sequence $(m_t)_{t=1}^T$ depends only on $M$ and the realized disturbances, it is identical under both gain sequences.

\textit{Step 1.}
Under $((K^*_t)_{t=1}^T,M)$, we have $v_t = -K^*_tx_t + m_t$, and hence $v_t + K^*_t x_t + k^*_t = a_t$, where $a_t\coloneqq m_t+k^*_t$ is independent of the state.
Similarly, under $((\hat{K}_t)_{t=1}^T,M)$, we have $v_t=-\hat{K}_t \hat{x}_t + m_t$, which gives $v_t+K^*_t\hat{x}_t+k^*_t = a_t- \D_t \hat{x}_t$.
Applying Lemma~\ref{lem:network-cost-diff} to both policies and taking the difference yields
\begin{align*}
    & J((\hat{K}_t)_{t=1}^T,M)-J((K^*_t)_{t=1}^T,M) \\
    & \quad = \sum_{t=1}^T \Big(\hat{x}_t^{\tp} \D_t^\tp S_t \D_t \hat{x}_t - 2a_t^{\tp} S_t \D_t \hat{x}_t \Big).
\end{align*}

\textit{Step 2.}
By Lemma~\ref{lem:network-riccati}(a), we have $\norm{S_t}\leq \norm{R_t}+\norm{P_{t+1}} \leq 1+2G.$
Setting $X\coloneqq W/(1-\g)^2$ and applying Lemmas~\ref{lem:network-mismatch}(a) and~\ref{lem:network-signals}, we obtain
\begin{align*}
    & J((\hat{K}_t)_{t=1}^T,M)-J((K^*_t)_{t=1}^T,M) \\
    &\qquad\leq  (1+2G) \sum_{t=1}^T\Big(\norm{\D_t}^2X^2+2\kappa_GW\norm{\D_t}X\Big)\\
    &\qquad\leq  \frac{(1+2G)W^2}{(1-\g)^2}\left(\frac{\g G}{(1-\g)^2}+2\kappa_G\right)
    \sum_{t=1}^T\norm{\D_t}.
\end{align*}
Applying Lemma~\ref{lem:network-mismatch}(c) then gives
$$J((\hat{K}_t)_{t=1}^T,M)-J((K^*_t)_{t=1}^T,M)\leq C_GW^2\big(V_T^R+\sqrt{G}\big).$$

\textit{Step 3.}
Let $C_t\coloneqq B_t^{-1}$, so that $R_t=\l C_t^{\tp} C_t$.
Then $$R_{t+1}-R_t=\l \big[C_{t+1}^{\tp}(C_{t+1}-C_t)+(C_{t+1}-C_t)^{\tp} C_t\big]$$ and $C_{t+1}-C_t=C_{t+1}(B_t-B_{t+1})C_t.$
Since $\norm{C_t}\leq \beta$ by Lemma~\ref{lem:network-Binv}, it follows that $\norm{R_{t+1}-R_t}\leq 2\l\beta^3 \norm{B_{t+1}-B_t}$. Summing this relation over $t$ yields $V_T^R\leq 2\l\beta^3 V_T$.
\hfill$\QED$